\documentclass[11pt]{amsart}
\usepackage{amsmath,amssymb,amsthm}
\usepackage[margin=1.15in]{geometry}
\usepackage[colorlinks=true,linkcolor=blue,citecolor=blue,urlcolor=blue]{hyperref}
\usepackage{tikz}
\usetikzlibrary{patterns}

\definecolor{riemblue}{RGB}{31,78,121}
\tikzset{
  riem/.style={x=1cm,y=1cm,font=\footnotesize},
  gapfill/.style={pattern=north east lines,pattern color=black!45},
  openfill/.style={fill=black!7},
  occ/.style={font=\footnotesize\bfseries,text=riemblue},
  nocc/.style={font=\footnotesize,text=black!45},
  curv/.style={anchor=east},
  item/.style={anchor=west},
  boxhead/.style={anchor=west,font=\footnotesize\itshape,text=black!65},
  leader/.style={draw=black!40,dotted,line width=0.6pt},
  head/.style={font=\footnotesize\itshape},
}
\newcommand{\rlgrad}[3]{\draw[riemblue,line width=0.6pt] (-0.12,#1) -- (0,#1);
  \node[anchor=east,#3] at (-0.17,#1) {#2};}
\newcommand{\rlgap}[2]{\fill[gapfill] (0,#1) rectangle (0.4,#2);
  \node[fill=white,inner sep=0.5pt] at (0.2,{(#1+#2)/2}) {$\varnothing$};}
\newcommand{\rlopen}[2]{\fill[openfill] (0,#1) rectangle (0.4,#2);
  \node[font=\footnotesize\bfseries,text=black!65] at (0.2,{(#1+#2)/2}) {?};}
\newcommand{\rlbox}[2]{%
  \draw[rounded corners=2pt,draw=riemblue!80,line width=0.5pt,fill=white]
    (1.1,{#1-#2}) rectangle (8.45,{#1+#2});
  \draw[riemblue,line width=1.1pt] (-0.12,#1) -- (1.1,#1);}
\newcommand{\rlyes}[1]{\fill (1.35,#1) circle (0.075);}
\newcommand{\rlno}[1]{\draw[line width=0.6pt,fill=white] (1.35,#1) circle (0.075);}
\newcommand{\rlat}[2]{\node[curv] at (-0.95,#1) {#2}; \draw[leader] (-0.92,#1) -- (-0.52,#1);}
\newcommand{\rlin}[2]{\node[curv] at (-0.95,#1) {#2}; \draw[leader] (-0.92,#1) -- (-0.03,#1);}

\newtheorem{theorem}{Theorem}[section]
\newtheorem{proposition}[theorem]{Proposition}
\newtheorem{lemma}[theorem]{Lemma}
\newtheorem{corollary}[theorem]{Corollary}
\newtheorem{mainthm}{Theorem}

\theoremstyle{remark}
\newtheorem{remark}[theorem]{Remark}
\newtheorem{example}[theorem]{Example}

\newcommand{\Riem}{\mathrm{Riem}}
\newcommand{\Scal}{\mathrm{Scal}}
\newcommand{\Ric}{\mathrm{Ric}}
\newcommand{\hs}{\mathord{\star}}
\newcommand{\tr}{\operatorname{tr}}
\newcommand{\Id}{\mathrm{Id}}
\newcommand{\lmax}{\lambda_{\max}}
\newcommand{\lmin}{\lambda_{\min}}
\newcommand{\R}{\mathbb{R}}
\newcommand{\Z}{\mathbb{Z}}
\newcommand{\RP}{\mathbb{RP}}
\newcommand{\CP}{\mathbb{CP}}
\newcommand{\Weyl}{\mathcal{W}}
\newcommand{\gFS}{g_{\mathrm{FS}}}

\title[The Riem invariant: values and maximal metrics]{The Riem invariant of closed four-manifolds:\\ values and maximal metrics}
\author{Mohammed Larbi Labbi}
\date{\today}
\address{Mathematics Department, College of Science, University of  Bahrain, P. O. Box  32038, Bahrain.}
\begin{document}

\begin{abstract}
On closed four-manifolds we study the smooth invariant $\Riem$, introduced by the author (J.~Topol.\ Anal.\ 18 (2026)), and the metrics attaining its value, called \emph{$\Riem$-maximal}. We prove that $\Riem(M)\in[0,2]\cup\{3,6\}$, with $6$ characterizing $S^4$ and $\RP^4$, and $3$ characterizing the manifolds with infinite fundamental group that admit positive isotropic curvature. Moreover, $\Riem(M)>2$ implies $\pi_2(M)=0$ and $b_2(M)=0$, while $\Riem(M)>1$ forces $\pi_1(M)$ to be virtually free. For $\Riem(M)\ge2$, every $\Riem$-maximal metric is locally symmetric: it has constant curvature for the value $6$, is a quotient of $S^3(r)\times\R$ for the value $3$, and is a multiple of the Fubini--Study metric on $\CP^2$ or a quotient of $S^2(r)\times S^2(r)$ for the value $2$. At the value $1$ this fails: the quotients of $(S^2,h)\times\R^2$, with $h$ any metric of positive curvature, are $\Riem$-maximal. We also establish sharp upper bounds for $\Riem$ of K\"ahler metrics and of Riemannian products in all dimensions, and discuss open questions on the values in $(0,1)$ and $(1,2)$ and on exotic smooth structures.
\end{abstract}

\maketitle

\section{Introduction and results}

Throughout, manifolds are four-dimensional, closed and connected unless stated otherwise. Let $(M,g)$ be a Riemannian $4$-manifold. As in \cite{La05}, we regard the Riemann tensor $R$ as a symmetric $(2,2)$ double form, that is, a symmetric bilinear form on $\Lambda^2TM$, normalized so that $R(e_i\wedge e_j,e_i\wedge e_j)$ is the sectional curvature of the plane spanned by orthonormal vectors $e_i,e_j$. A symmetric $(2,2)$ double form $\omega$ defines a symmetric operator on $\Lambda^2TM$ by $\langle\omega(x),y\rangle=\omega(x,y)$, which we denote by the same letter; for $R$ this is the curvature operator $R\colon\Lambda^2TM\to\Lambda^2TM$. Thus $\Scal=2\tr R$, and all eigenvalues of $R$ equal $1$ on the unit sphere. Let $\lmax$ denote the largest eigenvalue of $R$. Products, contractions and the double Hodge star are applied only to double forms, and compositions only to operators. The product of double forms is that of \cite{La05}; for symmetric $2$-tensors $h_1,h_2$ it is the Kulkarni--Nomizu product $h_1\cdot h_2$, and the double form $g^2=g\cdot g$ has associated operator $2\Id$. Following \cite{L}, set
\[
\Riem_t(g)=\Scal\,\frac{g^2}{2}-2tR\qquad(t\in\R),
\]
a double form whose associated operator is $\Scal\,\Id-2tR$. If $\Scal>0$, then
\[
\Riem(g)=\sup\bigl\{t\in(0,6)\colon\Riem_t(g)>0\bigr\}=\inf_M\frac{\Scal}{2\lmax}
\]
by \cite[(4)--(5)]{L}, and $\Riem(g)=0$ otherwise. The smooth invariant is $\Riem(M)=\sup_g\Riem(g)$, the supremum being taken over all Riemannian metrics on $M$. Neither invariant depends on an orientation, and $\Riem(cg)=\Riem(g)$ for every constant $c>0$. We call a metric $g$ on $M$ \emph{$\Riem$-maximal} if $\Riem(g)=\Riem(M)$.

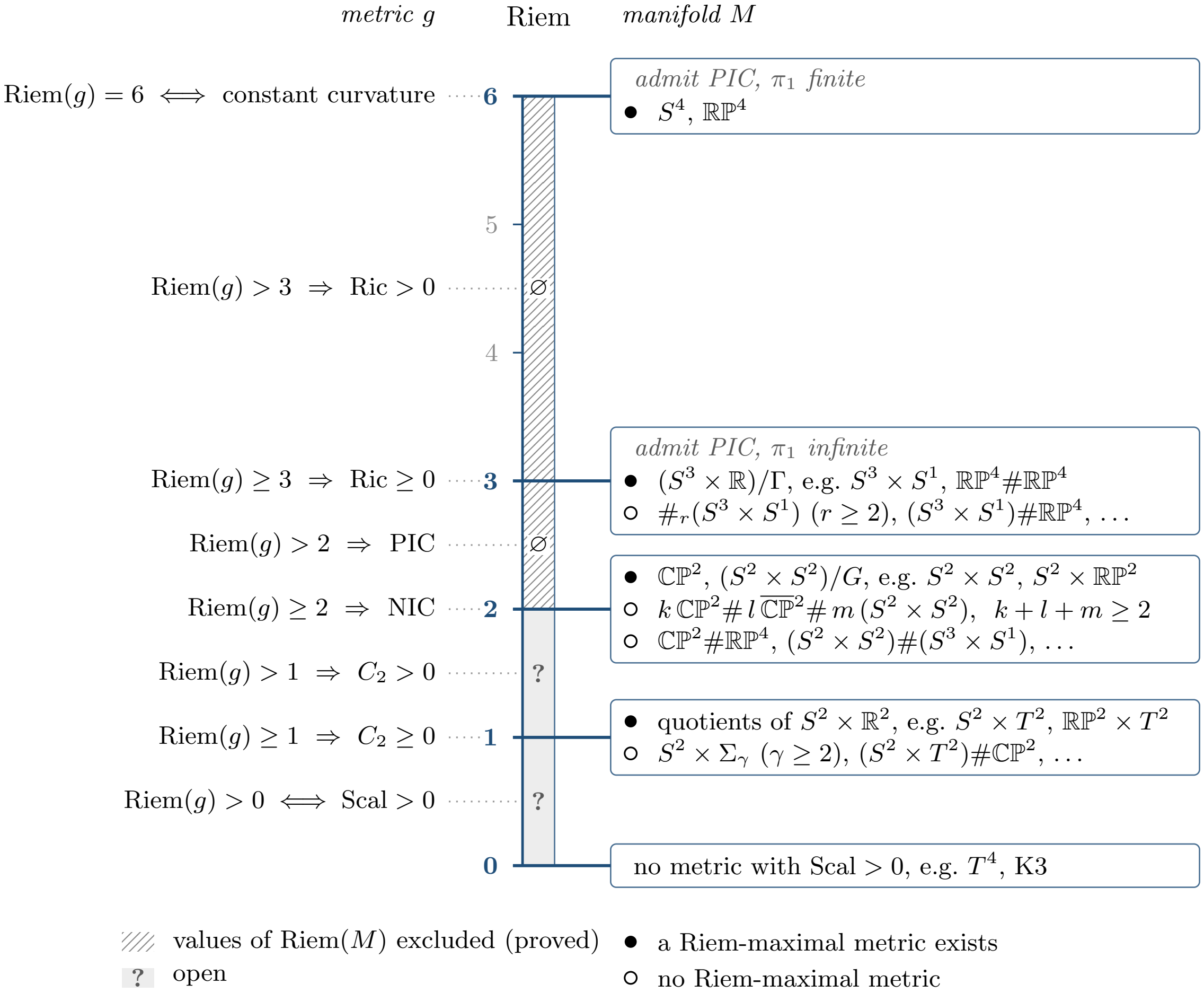
\begin{figure}[t]
\centering
\begin{tikzpicture}[riem]
  \rlopen{0}{1.6}
  \rlopen{1.6}{3.2}
  \rlgap{3.2}{4.8}
  \rlgap{4.8}{9.6}
  \draw[riemblue!80,line width=0.5pt] (0,0) rectangle (0.4,9.6);
  \draw[riemblue,line width=0.9pt] (0,0) -- (0,9.6);
  \rlbox{9.6}{0.47}
  \rlbox{4.8}{0.67}
  \rlbox{3.2}{0.67}
  \rlbox{1.6}{0.47}
  \rlbox{0}{0.27}
  \rlgrad{0}{0}{occ} \rlgrad{1.6}{1}{occ} \rlgrad{3.2}{2}{occ} \rlgrad{4.8}{3}{occ}
  \rlgrad{6.4}{4}{nocc} \rlgrad{8.0}{5}{nocc} \rlgrad{9.6}{6}{occ}
  \node[head,anchor=east] at (-0.95,10.6) {metric $g$};
  \node[font=\small] at (0.2,10.6) {$\Riem$};
  \node[head,anchor=west] at (1.1,10.6) {manifold $M$};
  \rlat{9.6}{$\Riem(g)=6\iff$ constant curvature}
  \rlin{7.2}{$\Riem(g)>3\ \Rightarrow\ \Ric>0$}
  \rlat{4.8}{$\Riem(g)\ge3\ \Rightarrow\ \Ric\ge0$}
  \rlin{4.0}{$\Riem(g)>2\ \Rightarrow\ $ PIC}
  \rlat{3.2}{$\Riem(g)\ge2\ \Rightarrow\ $ NIC}
  \rlin{2.4}{$\Riem(g)>1\ \Rightarrow\ C_2>0$}
  \rlat{1.6}{$\Riem(g)\ge1\ \Rightarrow\ C_2\ge0$}
  \rlin{0.8}{$\Riem(g)>0\iff\Scal>0$}
  \node[boxhead] at (1.25,9.8) {admit PIC, $\pi_1$ finite};
  \rlyes{9.4}    \node[item] at (1.55,9.4) {$S^4$, $\RP^4$};
  \node[boxhead] at (1.25,5.2) {admit PIC, $\pi_1$ infinite};
  \rlyes{4.8}    \node[item] at (1.55,4.8) {$(S^3\times\R)/\Gamma$, e.g.\ $S^3\times S^1$, $\RP^4\#\RP^4$};
  \rlno{4.4} \node[item] at (1.55,4.4) {$\#_r(S^3\times S^1)$ ($r\ge2$), $(S^3\times S^1)\#\RP^4$, \dots};
  \rlyes{3.6}    \node[item] at (1.55,3.6) {$\CP^2$, $(S^2\times S^2)/G$, e.g.\ $S^2\times S^2$, $S^2\times\RP^2$};
  \rlno{3.2} \node[item] at (1.55,3.2) {$k\,\CP^2\#\,l\,\overline{\CP}{}^2\#\,m\,(S^2\times S^2)$, \ $k+l+m\ge2$};
  \rlno{2.8} \node[item] at (1.55,2.8) {$\CP^2\#\RP^4$, $(S^2\times S^2)\#(S^3\times S^1)$, \dots};
  \rlyes{1.8}    \node[item] at (1.55,1.8) {quotients of $S^2\times\R^2$, e.g.\ $S^2\times T^2$, $\RP^2\times T^2$};
  \rlno{1.4} \node[item] at (1.55,1.4) {$S^2\times\Sigma_\gamma$ ($\gamma\ge2$), $(S^2\times T^2)\#\CP^2$, \dots};
  \node[item] at (1.25,0) {no metric with $\Scal>0$, e.g.\ $T^4$, K3};
  \fill[gapfill] (-5.0,-1.07) rectangle (-4.6,-0.83);
  \node[anchor=west] at (-4.5,-0.95) {values of $\Riem(M)$ excluded (proved)};
  \fill[openfill] (-5.0,-1.52) rectangle (-4.6,-1.28);
  \node[font=\footnotesize\bfseries,text=black!65] at (-4.8,-1.4) {?};
  \node[anchor=west] at (-4.5,-1.4) {open};
  \rlyes{-0.95}    \node[item] at (1.55,-0.95) {a $\Riem$-maximal metric exists};
  \rlno{-1.4}  \node[item] at (1.55,-1.4) {no $\Riem$-maximal metric};
\end{tikzpicture}
\caption{The $\Riem$ tower in dimension four, drawn to scale. Left: curvature of a metric $g$ implied by bounds on $\Riem(g)$ (Proposition~\ref{prop:NIC} and Lemma~\ref{lem:C2}). Right: closed $4$-manifolds $M$ at each value of $\Riem(M)$ (Theorems~\ref{thm:values}--\ref{thm:levelone}, Propositions~\ref{prop:two} and~\ref{prop:one}, Corollaries~\ref{cor:attained} and~\ref{cor:S2T2}). The boxes at $6$ and $3$ describe all such manifolds. At $3$ and at $2$, the first line lists all manifolds that carry a $\Riem$-maximal metric; the other entries at $2$ and the entries at $1$ are examples. Manifolds above the value $2$ have $\pi_2=0$ and $b_2=0$, and manifolds above the value $1$ have virtually free fundamental group (Theorem~\ref{thm:values}).}
\label{fig:ladder4}
\end{figure}

We denote by $S^n(r)$ the round $n$-sphere of radius $r$, by $\gFS$ the Fubini--Study metric on $\CP^2$, normalized to have holomorphic sectional curvature $4$, by $\Sigma_\gamma$ a closed orientable surface of genus $\gamma$, and by $k\,N$ the connected sum of $k$ copies of a manifold $N$. Recall \cite{MM} that $(M,g)$ has \emph{nonnegative isotropic curvature} (NIC) if
\begin{equation}\label{eq:iso}
K(e_1,e_2,e_3,e_4):=R_{1313}+R_{1414}+R_{2323}+R_{2424}-2R_{1234}\ \ge\ 0
\end{equation}
for every orthonormal frame $(e_1,\dots,e_4)$, where $R_{ijkl}=\langle R(e_i\wedge e_j),e_k\wedge e_l\rangle$, and \emph{positive isotropic curvature} (PIC) if the inequality is strict.

\subsection*{The values of \texorpdfstring{$\Riem$}{Riem}}
In dimension four, the results of \cite{L} exclude the values in $(4,6)$ and give $2\le\Riem(M)\le4$ for $M=S^2\times S^2$ and $M=\CP^2$. Our first result describes the values above $2$ and bounds $\Riem$ in terms of $\pi_1$ and $\pi_2$.

\begin{mainthm}\label{thm:values}
Let $M$ be a closed $4$-manifold.
\begin{enumerate}
\item[(1)] $\Riem(M)\in[0,2]\cup\{3,6\}$, and $\Riem(M)>2$ if and only if $M$ admits a metric of positive isotropic curvature.
\item[(2)] $\Riem(M)=6$ if and only if $M$ is diffeomorphic to $S^4$ or to $\RP^4$, and $\Riem(M)=3$ if and only if $M$ admits a metric of positive isotropic curvature and $\pi_1(M)$ is infinite.
\item[(3)] If $\Riem(M)>2$, then $\pi_2(M)=0$ and $b_2(M)=0$. If $\Riem(M)>1$, then $\pi_1(M)$ is virtually free.
\end{enumerate}
\end{mainthm}

By the classification of Chen, Tang and Zhu \cite{CTZ}, the manifolds with $\Riem(M)=3$ are the quotients $(S^3\times\R)/\Gamma$ of $S^3(1)\times\R$ by cocompact discrete groups of isometries acting freely, such as $S^3\times S^1$, and the connected sums of such quotients and copies of $\RP^4$ that have infinite fundamental group, such as $\#_r(S^3\times S^1)$ and $\RP^4\#\RP^4$. Part (3) rests on three facts: a metric with $\Riem(g)>2$ has positive isotropic curvature, so that $\pi_2(M)=0$ by the theorem of Micallef and Moore \cite{MM}; its Weitzenb\"ock operator on $2$-forms is positive (Proposition~\ref{prop:b2}); and a metric with $\Riem(g)>1$ has positive bi-Ricci curvature, so that $\pi_1(M)$ is virtually free by a theorem of Ma \cite{Ma}, based on work of Xu \cite{Xu}. The vanishing of $b_2$ was known for $\Riem(M)>4$ \cite[Theorem~5.1]{L}; the threshold $2$ is optimal. Part (3) also determines the macroscopic dimension of the universal cover of $M$ when $\Riem(M)>1$: it is $0$ if $\pi_1(M)$ is finite, and $1$ otherwise (Corollary~\ref{cor:macro}).

Part (3) gives upper bounds: $\Riem(M)\le2$ if $\pi_2(M)\ne0$, and $\Riem(M)\le1$ if $\pi_1(M)$ is not virtually free. Together with the surgery theorem of \cite{L}, they determine $\Riem$ for many manifolds. We obtain $\Riem=2$ for $\CP^2$, for the quotients of $S^2\times S^2$ by free isometric actions, and for all connected sums of these manifolds with each other and with manifolds of positive isotropic curvature (Proposition~\ref{prop:two}). We obtain $\Riem=1$ for the $S^2$-bundles over surfaces of genus at least one, for their connected sums with arbitrary manifolds $M_2$ such that $\Riem(M_2)\ge1$, and for a closed $4$-manifold with any prescribed finitely presented fundamental group that is not virtually free (Proposition~\ref{prop:one}). In particular, $\Riem(M)\in\{0,1,2\}$ for every closed symplectic $4$-manifold (Corollary~\ref{cor:symplectic}). Since $\Riem(S^2\times S^2)=\Riem(\CP^2)=2$ is not of the form $\binom j2$, this also answers the question raised in the Remark of \cite[Section~6.3]{L}. The value $0$ is taken exactly by the manifolds without metrics of positive scalar curvature, for instance $T^4$ \cite{GL83}. Figure~\ref{fig:ladder4} summarizes the picture.

\subsection*{Maximal metrics}
Recall that a metric $g$ on $M$ is $\Riem$-maximal if $\Riem(g)=\Riem(M)$. Our second result determines all $\Riem$-maximal metrics above the value $1$.

\begin{mainthm}\label{thm:rigidity}
Let $M$ be a closed $4$-manifold with $\Riem(M)\ge2$, and let $g$ be a Riemannian metric on $M$. Then $g$ is $\Riem$-maximal if and only if one of the following holds:
\begin{enumerate}
\item[(a)] $\Riem(M)=6$ and $g$ has constant sectional curvature;
\item[(b)] $\Riem(M)=3$ and $(M,g)$ is isometric to the quotient of $S^3(r)\times\R$, for some $r>0$, by a discrete group of isometries acting freely and cocompactly;
\item[(c)] $\Riem(M)=2$ and $(M,g)$ is isometric to $(\CP^2,c\,\gFS)$ for some $c>0$, or to the quotient of $S^2(r)\times S^2(r)$, for some $r>0$, by a finite group of isometries acting freely.
\end{enumerate}
In particular, every $\Riem$-maximal metric on a closed $4$-manifold with $\Riem(M)\ge2$ is locally symmetric.

More generally, let $(M,g)$ be any closed Riemannian $4$-manifold. If $\Riem(g)\ge3$ and $\pi_1(M)$ is infinite, then $(M,g)$ is as in \textup{(b)}. If $\Riem(g)\ge2$ and $M$ admits no metric of positive isotropic curvature, then $(M,g)$ is as in \textup{(c)}.
\end{mainthm}

Case (a) is \cite[Example~1.1(1)]{L}. For (b), a metric with $\Riem(g)\ge3$ has nonnegative Ricci curvature, and we use the splitting theorem of Cheeger and Gromoll \cite{CG}. For (c), a metric with $\Riem(g)\ge2$ has nonnegative isotropic curvature, and we use an argument of Seshadri \cite{Se}, based on the Ricci flow and the strong maximum principle of Brendle and Schoen \cite{BS08} (Lemma~\ref{lem:Se}), and a theorem of Micallef and Wang on Einstein metrics \cite{MW}, together with two sharp bounds, valid in all dimensions: a compact K\"ahler manifold of complex dimension $n\ge2$ satisfies $\Riem(g)\le n$, with equality only for K\"ahler--Einstein metrics (Theorem~\ref{thm:Kahler}), and a Riemannian product of manifolds of dimensions $n_i$ satisfies $\Riem(g)\le\sum_i\binom{n_i}2$ (Proposition~\ref{prop:product}). Up to conjugation, exactly seven nontrivial groups of isometries act freely on $S^2(r)\times S^2(r)$ (Proposition~\ref{prop:quotients}); hence, up to isometry and scaling, nine Riemannian manifolds occur in (c). The metrics in (b) include metrics on $S^3\times S^1$ that are not Riemannian products (Example~\ref{ex:twisted}). By Theorems~\ref{thm:values} and~\ref{thm:rigidity}, a closed Riemannian $4$-manifold with $\Riem(g)\ge3$ is diffeomorphic to $S^4$ or $\RP^4$, or isometric to a quotient of $S^3(r)\times\R$.

\begin{corollary}\label{cor:main}
\textup{(a)} $\Riem(S^2\times S^2)=2$, and a metric $g$ on $S^2\times S^2$ satisfies $\Riem(g)=2$ if and only if $(S^2\times S^2,g)$ is isometric to $S^2(r)\times S^2(r)$ for some $r>0$.

\textup{(b)} $\Riem(\CP^2)=2$, and a metric $g$ on $\CP^2$ satisfies $\Riem(g)=2$ if and only if $g=c\,\varphi^*\gFS$ for some constant $c>0$ and some diffeomorphism $\varphi$ of $\CP^2$.

\textup{(c)} Let $M=k\,\CP^2\#\,l\,\overline{\CP}^2\#\,m\,(S^2\times S^2)$ with $k+l+m\ge2$. Then $\Riem(M)=2$, and $\Riem(g)<2$ for every Riemannian metric $g$ on $M$.
\end{corollary}

Thus the supremum defining $\Riem(M)$ need not be attained. More generally, a closed $4$-manifold with $\Riem(M)=3$ carries a $\Riem$-maximal metric if and only if its fundamental group is virtually infinite cyclic, and a connected sum $M_1\#M_2$ with $\Riem=2$ carries none unless $M_1$ or $M_2$ is a homotopy $4$-sphere (Corollary~\ref{cor:attained}). For $\Riem(M)\ge2$, a $\Riem$-maximal metric on $M$ is Einstein if and only if $\pi_1(M)$ is finite (Remark~\ref{rem:einstein}).

At the value $1$ the picture is different: $\Riem$-maximal metrics need not be locally homogeneous.

\begin{mainthm}\label{thm:levelone}
\textup{(1)} Let $h$ be a metric of positive Gauss curvature on $S^2$, and let $(M,g)$ be the quotient of the Riemannian product $(S^2,h)\times\R^2$ by a discrete group of isometries acting freely and cocompactly. Then $\Riem(M)=1$, the metric $g$ is $\Riem$-maximal, and $\chi(M)=0$.

\textup{(2)} Conversely, let $M$ be a closed $4$-manifold with $\Riem(M)=1$, and assume that some finite cover of $M$ is orientable and admits a map of nonzero degree to $X\times T^2$ for some closed orientable surface $X$. Then every $\Riem$-maximal metric on $M$ is as in \textup{(1)}.
\end{mainthm}

Part (1) follows from Theorem~\ref{thm:values}, and part (2) from the rigidity theorem of Chu, Kwong and Lee \cite{CKL} for nonnegative bi-Ricci curvature. The hypothesis of (2) holds for $S^2\times T^2$, so that the $\Riem$-maximal metrics on $S^2\times T^2$ are exactly the metrics in (1). They form an infinite-dimensional family, since $h$ is arbitrary, and in general they are neither locally homogeneous nor Riemannian products (Example~\ref{ex:S2T2}). The hypothesis of (2) also holds for $S^2\times\Sigma_\gamma$ with $\gamma\ge2$ and for $(S^2\times T^2)\#\CP^2$; these manifolds have $\Riem=1$ and nonzero Euler characteristic, so they carry no $\Riem$-maximal metric (Corollary~\ref{cor:S2T2}). We do not know whether every $\Riem$-maximal metric at the value $1$ is as in (1).

\subsection*{Remarks and open questions}
Section~\ref{sec:questions} discusses three questions that these results leave open. All the $\Riem$-maximal metrics in Theorems~\ref{thm:rigidity} and~\ref{thm:levelone} have nonnegative curvature operator. We ask whether this holds for every $\Riem$-maximal metric; by a theorem of Hamilton \cite{Ha86}, this would determine the manifolds that carry such metrics. We ask whether $\Riem(M)$ can take a value in $(0,1)$ or in $(1,2)$. Finally, $\Riem$ is an invariant of the smooth structure and not of the homeomorphism type: a smooth quintic surface in $\CP^3$ has $\Riem=0$, whereas the manifold $9\,\CP^2\#44\,\overline{\CP}^2$, to which it is homeomorphic, has $\Riem=2$. For all the simply connected closed $4$-manifolds for which we know it, $\Riem(M)\in\{0,2,6\}$, and we ask whether this is always the case.

\subsection*{Organization}
Section~\ref{sec:algebra} contains the algebra of curvature operators in dimension four and the results from the literature that we use, and Section~\ref{sec:bounds} proves the bounds for products and for K\"ahler metrics. Section~\ref{sec:values} deals with the values of $\Riem$ and proves Theorem~\ref{thm:values}. The next two sections deal with $\Riem$-maximal metrics: Section~\ref{sec:main} proves Theorem~\ref{thm:rigidity} and Corollary~\ref{cor:main}, and Section~\ref{sec:one} proves Theorem~\ref{thm:levelone}. Section~\ref{sec:questions} contains the remarks and open questions.

\subsection*{AI disclosure.} The author used Large language models (LLMs) as an assistive tool in the development of the paper. The author takes full responsibility for all mathematical arguments and results.

\section{Preliminaries}\label{sec:algebra}

\subsection{Curvature operators and double forms}

Lemma~\ref{lem:split} below is stated for curvature operators and Lemma~\ref{lem:hodge} for double forms; we then explain how the two descriptions correspond.

Let $(V,g)$ be a Euclidean space of dimension $n$. For a symmetric endomorphism $h$ of $V$, let $D_h$ be the symmetric operator on $\Lambda^2V$ given by
\[
D_h(x\wedge y)=hx\wedge y+x\wedge hy .
\]
If $(e_i)$ is an orthonormal eigenbasis of $h$, with eigenvalues $h_i$, then $D_h(e_i\wedge e_j)=(h_i+h_j)\,e_i\wedge e_j$. Hence $D_{\Id}=2\Id$ and $\tr D_h=(n-1)\tr h$. Moreover, if $n\ge3$, then $D_h=0$ only for $h=0$, since $2h_i=(h_i+h_j)+(h_i+h_k)-(h_j+h_k)$ for distinct $i,j,k$.

From now on in this section, $n=4$ and $V$ is oriented. The Hodge star $\hs$ is a self-adjoint isometric involution of $\Lambda^2V$, whose $(\pm1)$-eigenspaces $\Lambda^\pm$ consist of the self-dual and the anti-self-dual $2$-forms. An algebraic curvature operator is a symmetric operator $R$ on $\Lambda^2V$ satisfying the first Bianchi identity. In an orthonormal basis we write $R_{ijkl}=\langle R(e_i\wedge e_j),e_k\wedge e_l\rangle$. We regard the Ricci tensor, $\langle\Ric x,y\rangle=\sum_i\langle R(e_i\wedge x),e_i\wedge y\rangle$, as a symmetric endomorphism of $V$, and we put $\Scal=\tr\Ric=2\tr R$ and $\Ric_0=\Ric-\frac14\Scal\,\Id$. The Weyl operator $\Weyl$ is defined by
\begin{equation}\label{eq:Weyl}
R=\Weyl+\tfrac12D_{\Ric_0}+\tfrac1{12}\Scal\,\Id ;
\end{equation}
in dimension four it commutes with $\hs$ \cite{Be}. With respect to $\Lambda^2=\Lambda^+\oplus\Lambda^-$ we write
\[
R=\begin{pmatrix}A&B\\B^{T}&C\end{pmatrix},
\]
and we denote by $a_1\le a_2\le a_3$ and $c_1\le c_2\le c_3$ the eigenvalues of $A$ and $C$. For a symmetric operator $R$ one computes, in an oriented orthonormal basis, $\tr(\hs\circ R)=2(R_{1234}+R_{1342}+R_{1423})$. Hence the first Bianchi identity gives $\tr A-\tr C=\tr(\hs\circ R)=0$, so that $\tr A=\tr C=\frac14\Scal$. Finally, the Weitzenb\"ock operator on $2$-forms is
\[
W_2=D_{\Ric}-2R .
\]

\begin{lemma}\label{lem:split}
Let $R$ be an algebraic curvature operator on $V$. Then the off-diagonal part of $R$ is
\begin{equation}\label{eq:offdiag}
\begin{pmatrix}0&B\\B^{T}&0\end{pmatrix}=\tfrac12\,D_{\Ric_0},
\end{equation}
so that $B=0$ if and only if $\Ric_0=0$. The operator $W_2$ preserves $\Lambda^+$ and $\Lambda^-$, and
\begin{equation}\label{eq:W2blocks}
W_2=\bigl(\tfrac12\Scal\,\Id-2A\bigr)\oplus\bigl(\tfrac12\Scal\,\Id-2C\bigr).
\end{equation}
In particular $\lmin(W_2)\ge\frac12(\Scal-4\lmax)$.
\end{lemma}

\begin{proof}
Let $h$ be a traceless symmetric endomorphism of $V$, and let $(e_i)$ be an oriented orthonormal eigenbasis of $h$. Then $\hs(e_i\wedge e_j)=\pm e_k\wedge e_l$ with $\{i,j,k,l\}=\{1,2,3,4\}$ and $h_k+h_l=-(h_i+h_j)$, so that $D_h\circ\hs=-\hs\circ D_h$; thus $D_h$ maps $\Lambda^\pm$ into $\Lambda^\mp$. Since $\Weyl$ and $\Id$ commute with $\hs$, \eqref{eq:Weyl} shows that the off-diagonal part of $R$ is $\frac12D_{\Ric_0}$, which is \eqref{eq:offdiag}; and $B=0$ if and only if $D_{\Ric_0}=0$, that is, $\Ric_0=0$. Next, $D_{\Ric}=D_{\Ric_0}+\frac14\Scal\,D_{\Id}=D_{\Ric_0}+\frac12\Scal\,\Id$, so that
\[
W_2=\tfrac12\Scal\,\Id+\bigl(D_{\Ric_0}-2R\bigr).
\]
By \eqref{eq:offdiag}, the off-diagonal part of $D_{\Ric_0}-2R$ vanishes, and its diagonal blocks are $-2A$ and $-2C$; this is \eqref{eq:W2blocks}. Finally, $A$ is the compression of $R$ to $\Lambda^+$, so $a_3\le\lmax$, and likewise $c_3\le\lmax$. Hence every eigenvalue of $W_2$ is at least $\frac12\Scal-2\lmax$.
\end{proof}

We now turn to double forms, following \cite{La05}. A double form of type $(p,q)$ on $V$ is an element of $\Lambda^pV^*\otimes\Lambda^qV^*$, that is, a bilinear form on $\Lambda^pV\times\Lambda^qV$. Double forms are multiplied by the rule $(\theta_1\otimes\theta_2)\cdot(\theta_3\otimes\theta_4)=(\theta_1\wedge\theta_3)\otimes(\theta_2\wedge\theta_4)$; on symmetric $(1,1)$ double forms this is the Kulkarni--Nomizu product. The contraction $c$ lowers the type by $(1,1)$:
\[
c\,\omega(x_1\wedge\dots\wedge x_{p-1},y_1\wedge\dots\wedge y_{q-1})=\sum_i\omega(e_i\wedge x_1\wedge\dots\wedge x_{p-1},e_i\wedge y_1\wedge\dots\wedge y_{q-1}).
\]
The double Hodge star maps type $(p,q)$ to type $(n-p,n-q)$ and is given by $\hs(\theta_1\otimes\theta_2)=\hs\theta_1\otimes\hs\theta_2$; for $p=q=2$ and $n=4$, $(\hs\omega)(x,y)=\omega(\hs x,\hs y)$. The double form of an algebraic curvature operator, $R(x,y)=\langle R(x),y\rangle$, is a symmetric $(2,2)$ double form satisfying the first Bianchi identity, with $cR=\Ric$ and $c^2R=\Scal$.

\begin{lemma}\label{lem:hodge}
Let $R$ be a symmetric $(2,2)$ double form on $V$ satisfying the first Bianchi identity, with $cR=\Ric$ and $c^2R=\Scal$, and let $\hs$ denote the double Hodge star. Then
\begin{equation}\label{eq:starR}
\hs R=R-g\cdot\Ric+\tfrac14\Scal\,g^2,\qquad \hs g^2=g^2 .
\end{equation}
Consequently, the double forms $W_2=g\cdot\Ric-2R$ and $\Riem_2=\frac12\Scal\,g^2-4R$ satisfy
\begin{equation}\label{eq:W2}
W_2=\tfrac14\bigl(\Riem_2+\hs\Riem_2\bigr).
\end{equation}
\end{lemma}

\begin{proof}
For a symmetric $(p,p)$ double form $\omega$ satisfying the first Bianchi identity on an $n$-dimensional space, \cite[Corollary~4.2]{La05} gives
\[
\hs\omega=\sum_{r=\max\{0,2p-n\}}^{p}\frac{(-1)^{r+p}}{r!}\,\frac{g^{n-2p+r}}{(n-2p+r)!}\,c^r\omega,
\qquad
\hs\Bigl(\frac{g^k}{k!}\Bigr)=\frac{g^{n-k}}{(n-k)!}\quad(0\le k\le n).
\]
For $n=4$, $p=2$ and $k=2$ these are the two identities in \eqref{eq:starR}. Therefore
\[
\hs\Riem_2=\tfrac12\Scal\,g^2-4\bigl(R-g\cdot\Ric+\tfrac14\Scal\,g^2\bigr)=4\,g\cdot\Ric-4R-\tfrac12\Scal\,g^2,
\]
and $\Riem_2+\hs\Riem_2=4\,g\cdot\Ric-8R=4W_2$.
\end{proof}

The two lemmas correspond to each other under the passage from a symmetric $(2,2)$ double form to its operator. The operator of $\hs\omega$ is $\hs\circ\omega\circ\hs$ \cite[Proposition~3.3]{La05}. By the formula for the product \cite[(2)]{La05}, $(g\cdot h)(x_1\wedge x_2,y_1\wedge y_2)=\langle D_h(x_1\wedge x_2),y_1\wedge y_2\rangle$, so the operator of $g\cdot h$ is $D_h$, and that of $g^2$ is $2\Id$. Hence the double form $W_2=g\cdot\Ric-2R$ of Lemma~\ref{lem:hodge} has the Weitzenb\"ock operator $W_2=D_{\Ric}-2R$ as its operator, $\Riem_2$ has the operator $\Scal\,\Id-4R$, and the first identity in \eqref{eq:starR} becomes
\[
\hs\circ R\circ\hs=R-D_{\Ric}+\tfrac12\Scal\,\Id .
\]
As $\hs\circ R\circ\hs=\begin{pmatrix}A&-B\\-B^{T}&C\end{pmatrix}$ and $D_{\Ric}-\frac12\Scal\,\Id=D_{\Ric_0}$, this is \eqref{eq:offdiag}, and the operator form of \eqref{eq:W2}, namely $W_2=\frac12\Scal\,\Id-(R+\hs\circ R\circ\hs)$, is \eqref{eq:W2blocks}. Since $\hs$ is an isometry, the operators of $\Riem_2$ and $\hs\Riem_2$ have the same smallest eigenvalue $\Scal-4\lmax$, and \eqref{eq:W2} gives the bound $\lmin(W_2)\ge\frac12(\Scal-4\lmax)$ once more. Lemma~\ref{lem:hodge} thus gives a second proof of Lemma~\ref{lem:split}, without the Weyl operator. In the rest of the paper we work with operators.

\subsection{Isotropic, Ricci and bi-Ricci curvature}

The following description of isotropic curvature in dimension four is well known \cite{Ha,MW}.

\begin{lemma}\label{lem:PIC}
For an orthonormal frame $(e_1,\dots,e_4)$ of $V$ let $K(e_1,e_2,e_3,e_4)$ be defined by \eqref{eq:iso}. Then the minimum of $K$ over all orthonormal frames is $\lmin(W_2)$. In particular, $R$ has nonnegative (resp.\ positive) isotropic curvature if and only if $W_2\ge0$ (resp.\ $W_2>0$).
\end{lemma}

\begin{proof}
For a positively oriented frame, $\alpha=e_1\wedge e_3-e_2\wedge e_4$ and $\beta=e_1\wedge e_4+e_2\wedge e_3$ are orthogonal elements of $\Lambda^+$ of norm $\sqrt2$, and $K=\langle R\alpha,\alpha\rangle+\langle R\beta,\beta\rangle$ by the first Bianchi identity. All such pairs arise, so the minimum of $K$ over positive frames is $2(a_1+a_2)$, which by \eqref{eq:W2blocks} and $\tr A=\frac14\Scal$ is the smallest eigenvalue $\frac12\Scal-2a_3$ of $W_2$ on $\Lambda^+$. Negative frames give $2(c_1+c_2)$ in the same way.
\end{proof}

\begin{proposition}\label{prop:NIC}
Let $R$ be an algebraic curvature operator on $V$. Then
\[
K(e_1,e_2,e_3,e_4)\ \ge\ \tfrac12\bigl(\Scal-4\lmax\bigr)
\]
for every orthonormal frame of $V$. Consequently, a Riemannian $4$-manifold $(M,g)$ with $\Riem(g)\ge2$ has nonnegative isotropic curvature, and one with $\Riem(g)>2$ has positive isotropic curvature.
\end{proposition}

\begin{proof}
By Lemmas~\ref{lem:PIC} and~\ref{lem:split}, $\min K=\lmin(W_2)\ge\frac12(\Scal-4\lmax)$. If $\Riem(g)\ge2$, then $\Scal>0$ and $\Scal\ge4\lmax$ at every point, since $\Riem(g)=\inf_M\Scal/(2\lmax)$; hence $K\ge0$ for all frames. If $\Riem(g)>2$, then $\Scal>4\lmax$ everywhere and $K>0$.
\end{proof}

For orthonormal vectors $e_1,e_2$, the \emph{bi-Ricci curvature} is $C_2(e_1,e_2)=\Ric(e_1,e_1)+\Ric(e_2,e_2)-\sec(e_1,e_2)$; it is the $2$-intermediate curvature of Brendle, Hirsch and Johne \cite{BHJ}. The next lemma is the four-dimensional case of \cite[Proposition~2.1 and Theorem~2.2]{L}.

\begin{lemma}\label{lem:C2}
Let $(M,g)$ be a Riemannian $4$-manifold, and let $(e_1,\dots,e_4)$ be an orthonormal frame. Then
\[
\Ric(e_1,e_1)\ \ge\ \tfrac12\Scal-3\lmax,\qquad C_2(e_1,e_2)=\tfrac12\Scal-\sec(e_3,e_4)\ \ge\ \tfrac12\Scal-\lmax .
\]
Consequently, $\Riem(g)\ge3$ implies $\Ric\ge0$, and $\Riem(g)>3$ implies $\Ric>0$; $\Riem(g)\ge1$ implies $C_2\ge0$, and $\Riem(g)>1$ implies $C_2>0$.
\end{lemma}

\begin{proof}
The six sectional curvatures $\sec(e_p,e_q)$, $p<q$, add up to $\frac12\Scal$, and each of them is at most $\lmax$. Now $\Ric(e_1,e_1)$ is $\frac12\Scal$ minus the three sectional curvatures of the planes orthogonal to $e_1$, and $C_2(e_1,e_2)$ is the sum of all of them except $\sec(e_3,e_4)$.
\end{proof}

\subsection{Results from the literature}\label{sec:cited}

We collect the results that are used in the proofs. A Riemannian manifold is \emph{locally irreducible} if its restricted holonomy group acts irreducibly on the tangent space, and \emph{locally reducible} otherwise. By the de Rham decomposition theorem \cite[Chapter~10]{Be}, the universal Riemannian cover of a complete manifold is isometric to a product $\R^j\times M_1\times\dots\times M_s$ of a Euclidean space with complete, simply connected, irreducible manifolds $M_i$ of dimensions $n_i\ge2$, unique up to order; the manifold is locally reducible if and only if $j+s\ge2$.

\begin{theorem}[{\cite[Example~1.1(1) and Theorem~4.1]{L}}]\label{thm:L}
\textup{(a)} A metric $g$ on a closed $4$-manifold satisfies $\Riem(g)=6$ if and only if it has constant positive sectional curvature.

\textup{(b)} Let $q\in\{3,4\}$ and $0\le t<\binom{q-1}2$. If a closed $4$-manifold $M$ is obtained by surgeries of codimension at least $q$ from a closed, not necessarily connected, $4$-manifold that carries a metric with $\Riem>t$, then $M$ carries a metric with $\Riem>t$.
\end{theorem}

A connected sum $M_1\#M_2$ is obtained from the disjoint union of $M_1$ and $M_2$ by a surgery of codimension $4$, and a surgery on an embedded circle has codimension $3$. Hence (b) gives, as in \cite[Corollary~4.2]{L},
\begin{equation}\label{eq:sum}
\Riem(M_1\#M_2)\ \ge\ \min\{\Riem(M_1),\Riem(M_2),3\},
\end{equation}
and $\Riem(M)\ge1$ whenever $M$ is obtained by surgeries of codimension at least $3$ from a closed manifold each of whose components has $\Riem\ge1$.

\begin{theorem}[Chen--Tang--Zhu \cite{CTZ}]\label{thm:CTZ}
A compact $4$-manifold with positive isotropic curvature is diffeomorphic to $S^4$, to $\RP^4$, to a quotient $(S^3\times\R)/\Gamma$ of $S^3(1)\times\R$ by a cocompact discrete group $\Gamma$ of isometries acting freely, or to a connected sum of finitely many such manifolds.
\end{theorem}

\begin{theorem}[Micallef--Moore \cite{MM}]\label{thm:MM}
A compact manifold $M$ of dimension $n\ge4$ with positive isotropic curvature satisfies $\pi_k(M)=0$ for $2\le k\le n/2$.
\end{theorem}

\begin{lemma}[after Seshadri {\cite[Section~4]{Se}}]\label{lem:Se}
Let $(M,g)$ be a closed, locally irreducible Riemannian $4$-manifold with nonnegative isotropic curvature and positive scalar curvature. If $M$ admits no metric of positive isotropic curvature, then the universal Riemannian cover of $(M,g)$ is a K\"ahler manifold.
\end{lemma}

\begin{proof}
Let $g(t)$, $t\in[0,T)$, be the solution of the Ricci flow with $g(0)=g$. Its isotropic curvature remains nonnegative \cite{BS09} and its scalar curvature remains positive. Fix $t\in(0,T)$. By assumption $g(t)$ does not have positive isotropic curvature, so $K=0$ for some orthonormal frame at some point $p$. By \cite[Proposition~8]{BS08}, the set of orthonormal frames with $K=0$ is invariant under parallel transport. If the restricted holonomy group of $g(t)$ were $SO(4)$, then $K$ would vanish on all frames at $p$ of one orientation. By the proof of Lemma~\ref{lem:PIC}, this gives $A=0$ or $C=0$, hence $\Scal=0$ at $p$, a contradiction.

So the holonomy algebra $\mathfrak h$ of $g(t)$ is a proper subalgebra of $\mathfrak{so}(4)=\Lambda^+\oplus\Lambda^-$. If both projections $\mathfrak h\to\Lambda^\pm\cong\mathfrak{so}(3)$ are surjective, then $\mathfrak h$ is the graph of an isomorphism $\Lambda^+\to\Lambda^-$; it is then conjugate to the standard $\mathfrak{so}(3)$, and it fixes a line. Otherwise one projection has rank at most one, and $\mathfrak h$ commutes with an orthogonal complex structure. Hence, on the universal cover $\tilde M$, the lift of $g(t)$ admits a parallel line field or a parallel orthogonal complex structure.

Choose $t_i\to0$ such that the same alternative holds for all $i$. The metrics $g(t_i)$ converge smoothly to $g$, and the parallel tensors in question (the orthogonal projections onto the line fields, or the complex structures) have constant norm. After passing to a subsequence they converge to a parallel tensor of the same type for the lift of $g$. A parallel line field is excluded because $g$ is locally irreducible. So the lift of $g$ is a K\"ahler metric.
\end{proof}

\begin{theorem}[Micallef--Wang {\cite[Theorem~4.4]{MW}}, Brendle \cite{Br}]\label{thm:Einstein}
A compact Einstein manifold of dimension $n\ge4$ with nonnegative isotropic curvature is locally symmetric.
\end{theorem}

\begin{theorem}[Cheeger--Gromoll \cite{CG}]\label{thm:CG}
The universal Riemannian cover of a compact manifold with nonnegative Ricci curvature is isometric to a product $N\times\R^k$, where $N$ is compact.
\end{theorem}

\begin{theorem}[Ma {\cite[Theorem~1.6]{Ma}}; see also Xu \cite{Xu}]\label{thm:Ma}
Let $M$ be a closed $4$-manifold that admits a metric of positive bi-Ricci curvature. Then $\pi_1(M)$ is virtually free.
\end{theorem}

\begin{theorem}[Chu--Kwong--Lee {\cite[Theorem~1.1]{CKL}}]\label{thm:CKL}
Let $(N,g)$ be a closed orientable Riemannian $4$-manifold with nonnegative bi-Ricci curvature that admits a map of nonzero degree to $X\times T^2$ for some closed orientable surface $X$. Then $(N,g)$ is isometrically covered by a Riemannian product $X'\times\R^2$, where $X'$ is a compact surface and $\R^2$ is flat.
\end{theorem}

\section{Two sharp bounds}\label{sec:bounds}

The following bound holds for Riemannian products in every dimension; we use the convention $\binom12=0$.

\begin{proposition}\label{prop:product}
Let $(M,g)=(M_1\times\dots\times M_k,\,g_1\oplus\dots\oplus g_k)$ be a Riemannian product of compact Riemannian manifolds $(M_i,g_i)$ of dimensions $n_i\ge1$, and assume that $g$ has positive scalar curvature. Then
\[
\Riem(g)\le\sum_{i=1}^k\binom{n_i}2 .
\]
Equality holds if and only if all factors of dimension at least $2$ have constant sectional curvature, equal to one positive constant. The only exception is when exactly one factor has dimension at least $2$ and this factor is a surface: then equality always holds.
\end{proposition}

\begin{proof}
At a point $x=(x_1,\dots,x_k)$ of $M$,
\[
\Lambda^2T_xM=\bigoplus_i\Lambda^2T_{x_i}M_i\ \oplus\ \bigoplus_{i<j}T_{x_i}M_i\wedge T_{x_j}M_j ,
\]
and the curvature operator of $g$ is $R=R_1\oplus\dots\oplus R_k\oplus0$, where $R_i=R_i(x_i)$ is the curvature operator of $g_i$ at $x_i$ (and $\Lambda^2T_{x_i}M_i=0$ if $n_i=1$). Let $N=\sum_i\binom{n_i}2$, and let $I$ be the set of indices $i$ with $n_i\ge2$. Since $R_i$ acts on a space of dimension $\binom{n_i}2$ and $\lmax(R_i)\le\lmax$,
\begin{equation}\label{eq:prodbound}
\Scal=2\sum_{i\in I}\tr R_i\le2\sum_{i\in I}\binom{n_i}2\lmax(R_i)\le2N\lmax .
\end{equation}
As $\Scal>0$, we get $\lmax>0$ and $\Scal/(2\lmax)\le N$ at every point; hence $\Riem(g)=\inf_M\Scal/(2\lmax)\le N$. Moreover, $\Riem(g)=N$ if and only if equality holds in \eqref{eq:prodbound} at every point, that is, if and only if
\begin{equation}\label{eq:prodeq}
R_i(x_i)=\lmax(x)\,\Id\qquad\text{for all }x\in M\text{ and all }i\in I.
\end{equation}
Assume \eqref{eq:prodeq}. If $I$ contains two indices $i\ne j$, then, as $x_i$ and $x_j$ vary independently, the eigenvalues of $R_i(x_i)$ and of $R_j(x_j)$ are one and the same constant $\kappa=\lmax>0$, so that every factor $M_i$ with $i\in I$ has constant sectional curvature $\kappa$. If $I=\{i\}$ and $n_i\ge3$, then $R_i$ is a multiple of the identity at each point, so $g_i$ has constant sectional curvature by Schur's lemma, and this curvature is positive since $\Scal>0$. If $I=\{i\}$ and $n_i=2$, then $\Lambda^2T_{x_i}M_i$ is a line on which $R_i$ acts by $\frac12\Scal>0$, so that $R_i=\lmax\Id$ and \eqref{eq:prodeq} holds for every such product. Conversely, if every factor $M_i$ with $i\in I$ has constant sectional curvature $\kappa>0$, then $R_i=\kappa\Id$ for $i\in I$ and $\lmax=\kappa$, so \eqref{eq:prodeq} holds.
\end{proof}

\begin{example}\label{ex:product}
(1) For a product $g=g_1\oplus g_2$ of two surfaces with Gauss curvatures $K_1(x)$ and $K_2(y)$, the curvature operator at $(x,y)$ has eigenvalue $K_1(x)$ on the area form of the first factor, $K_2(y)$ on that of the second, and $0$ on the four-dimensional space of mixed $2$-forms; thus
\begin{equation}\label{eq:product}
\Scal=2(K_1+K_2),\qquad \lmax=\max\{K_1,K_2,0\}.
\end{equation}
For instance, $\Riem\bigl(S^2(r_1)\times S^2(r_2)\bigr)=1+\min\{r_1,r_2\}^2/\max\{r_1,r_2\}^2\in(1,2]$, which equals $2$ exactly when $r_1=r_2$.

(2) Three products serve as models in Theorems~\ref{thm:rigidity} and~\ref{thm:levelone}. The curvature operator of $S^3(r)\times\R$ has eigenvalues $r^{-2}$ and $0$, each of multiplicity three, so that $\Scal/(2\lmax)=3$; for $S^2(r)\times S^2(r)$ this ratio is $2$; and for $(S^2,h)\times\R^2$, where $h$ has Gauss curvature $K_h>0$, one has $\Scal=2K_h$ and $\lmax=K_h$, so that the ratio is $1$. Since $\Riem(g)=\inf_M\Scal/(2\lmax)$, every closed Riemannian manifold locally isometric to one of these products has $\Riem=3$, $2$ and $1$, respectively.
\end{example}

The following bound holds for K\"ahler metrics in every dimension.

\begin{theorem}\label{thm:Kahler}
Let $(M,g,J)$ be a compact K\"ahler manifold of complex dimension $n\ge2$ with positive scalar curvature, and let $R$ and $\lmax$ be as in the introduction, so that $\tr R=\frac12\Scal$ and $\Riem(g)=\inf_M\Scal/(2\lmax)$. Then
\[
\Riem(g)\le n .
\]
If $\Riem(g)=n$, then $g$ is K\"ahler--Einstein.
\end{theorem}

\begin{proof}
Let $\omega(X,Y)=g(JX,Y)$ be the K\"ahler form and $\rho(X,Y)=\Ric(JX,Y)$ the Ricci form. The first Bianchi identity and the $J$-invariance of $R$ give the classical identity $R\omega=\rho$. In a unitary frame $(e_1,Je_1,\dots,e_n,Je_n)$ one has $\omega=\sum_ie_i\wedge Je_i$, hence, since $\Ric$ is $J$-invariant,
\[
|\omega|^2=n,\qquad \langle R\omega,\omega\rangle=\langle\rho,\omega\rangle=\sum_{i=1}^n\Ric(Je_i,Je_i)=\tfrac12\Scal .
\]
Thus $\lmax\ge\langle R\omega,\omega\rangle/|\omega|^2=\Scal/(2n)$ at every point, and $\Riem(g)\le n$. If $\Riem(g)=n$, then $\lmax=\Scal/(2n)$ everywhere, so $\omega$ maximizes the Rayleigh quotient of $R$ and is an eigenvector: $\rho=R\omega=\frac{\Scal}{2n}\,\omega$, that is, $\Ric=\frac{\Scal}{2n}\,g$. Since $n\ge2$, Schur's lemma shows that $\Scal$ is constant, so $g$ is K\"ahler--Einstein.
\end{proof}

By \cite[Example~1.1(4)]{L}, the Fubini--Study metric on $\CP^n$ has $\Riem=n$, so the bound in Theorem~\ref{thm:Kahler} is sharp. The proof of Theorem~\ref{thm:Kahler} is pointwise and does not use compactness: every K\"ahler manifold of complex dimension $n\ge2$ satisfies $\Scal\le2n\,\lmax$ at every point, and if equality holds at every point, then the metric is K\"ahler--Einstein.

\section{The values of \texorpdfstring{$\Riem$}{Riem}}\label{sec:values}

\begin{proposition}\label{prop:b2}
Let $(M,g)$ be a closed Riemannian $4$-manifold. If $\Riem(g)>2$, then $b_2(M)=0$. If $\Riem(g)\ge2$, then every harmonic $2$-form on $(M,g)$ is parallel.
\end{proposition}

\begin{proof}
If $\Riem(g)\ge2$, then $\Scal\ge4\lmax$ at every point, hence $W_2\ge0$ by Lemma~\ref{lem:split}, applied in each tangent space with either orientation; if $\Riem(g)>2$, then $W_2>0$. For a harmonic $2$-form $\omega$, the Weitzenb\"ock formula $\Delta=\nabla^*\nabla+W_2$ gives
\[
0=\int_M|\nabla\omega|^2+\int_M\langle W_2\,\omega,\omega\rangle .
\]
Hence $\nabla\omega=0$, and $\omega=0$ if $W_2>0$.
\end{proof}

\begin{proof}[Proof of Theorem~\ref{thm:values}]
Let $\mathcal F$ be the class of closed $4$-manifolds diffeomorphic to $S^4$, to $\RP^4$, to a quotient $(S^3\times\R)/\Gamma$ as in Theorem~\ref{thm:CTZ}, or to a connected sum of finitely many such manifolds. Every $M\in\mathcal F$ satisfies $\Riem(M)\ge3$: the round metrics on $S^4$ and $\RP^4$ have $\Riem=6$, the quotients $(S^3\times\R)/\Gamma$ carry metrics with $\Riem=3$ (Example~\ref{ex:product}), and connected sums are covered by \eqref{eq:sum}.

(1) and (2). If $\Riem(M)>2$, some metric on $M$ has $\Riem(g)>2$, hence positive isotropic curvature by Proposition~\ref{prop:NIC}. If $M$ admits a metric of positive isotropic curvature, then $M\in\mathcal F$ by Theorem~\ref{thm:CTZ}, and so $\Riem(M)\ge3$. Thus $\Riem(M)>2$ if and only if $M$ admits a metric of positive isotropic curvature, if and only if $M\in\mathcal F$. Let now $M\in\mathcal F$. By van Kampen's theorem, $\pi_1(M)$ is the free product of the fundamental groups of the summands; the groups $\Gamma$ are infinite, since they act cocompactly on $S^3\times\R$, and $\pi_1(\RP^4)=\Z_2$. Hence $\pi_1(M)$ is finite if and only if $M$ is diffeomorphic to $S^4$ or to $\RP^4$, and then $\Riem(M)=6$, the largest possible value. If $\pi_1(M)$ is infinite, then $M$ carries no metric of positive Ricci curvature by Myers' theorem, so that $\Riem(g)\le3$ for every metric $g$ on $M$ by Lemma~\ref{lem:C2}; hence $\Riem(M)=3$.

(3) If $\Riem(M)>2$, then $M$ carries a metric $g$ with $\Riem(g)>2$. It has positive isotropic curvature, so that $\pi_2(M)=0$ by Theorem~\ref{thm:MM}, and $b_2(M)=0$ by Proposition~\ref{prop:b2}. If $\Riem(M)>1$, then $M$ carries a metric with $\Riem(g)>1$. It has positive bi-Ricci curvature by Lemma~\ref{lem:C2}, and $\pi_1(M)$ is virtually free by Theorem~\ref{thm:Ma}.
\end{proof}

The two upper bounds in Theorem~\ref{thm:values}(3) are attained on large classes of manifolds.

\begin{proposition}\label{prop:two}
\textup{(a)} $\Riem(M)=2$ if $M$ is diffeomorphic to $\CP^2$ or to the quotient $(S^2\times S^2)/G$ of $S^2(1)\times S^2(1)$ by a finite group $G$ of isometries acting freely, for instance to $S^2\times S^2$, $S^2\times\RP^2$ or $\RP^2\times\RP^2$.

\textup{(b)} Let $M=M_1\#\dots\#M_k$ be a connected sum of closed $4$-manifolds such that $\Riem(M_i)\ge2$ for all $i$ and $\pi_2(M_i)\ne0$ for some $i$. Then $\Riem(M)=2$.
\end{proposition}

Examples for (b) are the connected sums of copies of $\CP^2$, $\overline{\CP}^2$ and $S^2\times S^2$, and $\CP^2\#\RP^4$, $(S^2\times S^2)\#(S^3\times S^1)$ and $(\RP^2\times\RP^2)\#(\RP^2\times\RP^2)$; the last one has $b_2=0$.

\begin{proof}
(a) The metric $\gFS$ has $\Riem=2$ \cite[Example~1.1(4)]{L}, and so has the metric induced by $S^2(1)\times S^2(1)$ on a quotient (Example~\ref{ex:product}); thus $\Riem(M)\ge2$. The universal cover of $M$ is $\CP^2$ or $S^2\times S^2$, so that $\pi_2(M)\ne0$ and $\Riem(M)\le2$ by Theorem~\ref{thm:values}(3).

(b) By \eqref{eq:sum}, $\Riem(M)\ge2$. Let $\pi_2(M_j)\ne0$, and let $c\colon M\to M_j$ be the map that collapses the other summands to a point $q$; it restricts to a diffeomorphism from an open subset of $M$ onto $M_j\setminus\{q\}$. A map $S^2\to M_j$ that is not null-homotopic is homotopic to a map that avoids $q$, since $\dim M_j=4$, and hence to $c\circ f$ for some map $f\colon S^2\to M$. Then $f$ is not null-homotopic, so that $\pi_2(M)\ne0$ and $\Riem(M)\le2$ by Theorem~\ref{thm:values}(3).
\end{proof}

\begin{proposition}\label{prop:one}
Let $M$ be a closed $4$-manifold whose fundamental group is not virtually free. Then $\Riem(M)\le1$, and $\Riem(M)=1$ in each of the following cases:
\begin{enumerate}
\item[(a)] $M$ is obtained by surgeries of codimension at least $3$ from a closed $4$-manifold each of whose components has $\Riem\ge1$; for instance, $M=M_1\#M_2$ with $\Riem(M_1)\ge1$ and $\Riem(M_2)\ge1$;
\item[(b)] $M$ is the quotient of $S^2(1)\times\R^2$ or of $S^2(1)\times H^2$, where $H^2$ is the hyperbolic plane, by a discrete group of isometries acting freely and cocompactly.
\end{enumerate}
The fundamental groups of the manifolds in \textup{(b)} are never virtually free. Moreover, every finitely presented group that is not virtually free is the fundamental group of a closed orientable $4$-manifold with $\Riem=1$.
\end{proposition}

The manifolds in (b) include $S^2\times\Sigma_\gamma$ and the nontrivial $S^2$-bundle over $\Sigma_\gamma$ with orientable total space, for every $\gamma\ge1$, as well as $\RP^2\times T^2$ and $\RP^2\times\Sigma_\gamma$. Indeed, the nontrivial bundle is associated with a representation of $\pi_1(\Sigma_\gamma)$ in $SO(3)$ with nonzero second Stiefel--Whitney class: for $\gamma=1$, send the generators to rotations by $\pi$ about two orthogonal axes; for $\gamma\ge2$, compose with a map $\Sigma_\gamma\to T^2$ of degree one. Examples for (a) are $(S^2\times T^2)\#\CP^2$, $(S^2\times T^2)\#\RP^4$ and $(S^2\times\Sigma_2)\#(S^3\times S^1)$. For $S^2\times T^2$, and for the connected sums $(S^2\times T^2)\#M_2$ with $\Riem(M_2)\ge1$, the value $1$ was obtained in \cite[Theorems~E and~G]{L}.

\begin{proof}
The bound $\Riem(M)\le1$ is Theorem~\ref{thm:values}(3). In case (a), $\Riem(M)\ge1$ by Theorem~\ref{thm:L}(b) with $q=3$, as noted after \eqref{eq:sum}.

(b) Let $\Gamma$ be the group in question. By the uniqueness of the de Rham decomposition, each of its elements is a product of an isometry of $S^2(1)$ and an isometry of the second factor. Hence $\Gamma$ also acts by isometries on $S^2(r)\times\R^2$, respectively on $S^2(r)\times H^2$, for every $r>0$. By \eqref{eq:product}, the induced metrics on $M$ have $\Riem=1$ in the first case and $\Riem=1-r^2$, for $r<1$, in the second. Thus $\Riem(M)\ge1$. Since the isometry group of $S^2(1)$ is compact, the image of $\Gamma$ in the isometry group of the second factor is discrete and cocompact, and the kernel is finite. By Bieberbach's theorem, respectively by Selberg's lemma, the image contains with finite index the fundamental group of a closed orientable surface of genus at least one. Hence $\Gamma$ is not virtually free: a free subgroup of finite index of $\Gamma$ would meet the finite kernel trivially, and a subgroup of finite index of it would embed with finite index in a surface group; but the fundamental groups of closed orientable surfaces of genus at least one are not free. Thus $\Riem(M)\le1$.

Finally, let $G$ be a finitely presented group with generators $x_1,\dots,x_k$ and relators $r_1,\dots,r_l$. Surgery on $l$ disjoint embedded circles in $\#_k(S^3\times S^1)$ that represent $r_1,\dots,r_l$ in the free group $\pi_1(\#_k(S^3\times S^1))$ yields a closed orientable $4$-manifold $M_G$ with $\pi_1(M_G)\cong G$; compare \cite{Carr}. These surgeries have codimension $3$, and $\Riem(\#_k(S^3\times S^1))\ge3$ by Theorem~\ref{thm:values}. Hence $\Riem(M_G)\ge1$ by Theorem~\ref{thm:L}(b), with equality if $G$ is not virtually free.
\end{proof}

\begin{corollary}\label{cor:symplectic}
Let $M$ be a closed symplectic $4$-manifold. Then $\Riem(M)=2$ if $M$ is diffeomorphic to a rational surface, $\Riem(M)=1$ if $M$ is diffeomorphic to an irrational ruled surface, and $\Riem(M)=0$ otherwise.
\end{corollary}

\begin{proof}
By a theorem of Liu \cite{Liu}, a closed symplectic $4$-manifold that admits a metric of positive scalar curvature is diffeomorphic to a rational or a ruled surface. Rational surfaces are diffeomorphic to $\CP^2$, to $S^2\times S^2$ or to $\CP^2\#k\,\overline{\CP}^2$, and have $\Riem=2$ by Proposition~\ref{prop:two}. Irrational ruled surfaces are diffeomorphic to $E\#k\,\overline{\CP}^2$ with $k\ge0$, where $E$ is an $S^2$-bundle over $\Sigma_\gamma$ with $\gamma\ge1$; their fundamental group $\pi_1(\Sigma_\gamma)$ is not virtually free, and they have $\Riem=1$ by Proposition~\ref{prop:one}.
\end{proof}

Finally we consider the universal cover. Recall \cite{Gr} that a metric space $X$ has \emph{macroscopic dimension} at most $k$ if there is a continuous map from $X$ to a $k$-dimensional polyhedron whose fibres have uniformly bounded diameter. For a closed manifold $M$, let $\dim_{mc}(M)$ be the macroscopic dimension of its universal cover; it does not depend on the metric lifted from $M$. In \cite[Section~2.2.4]{L} it is conjectured that, for closed $n$-manifolds and $1\le d\le n-1$, the inequality $\Riem(M)>\binom{n-d}2$ implies $\dim_{mc}(M)<d$. For $n=4$, the case $d=3$ is Gromov's conjecture \cite{Gr}, and the cases $d=1$ and $d=2$ are verified in \cite{L}. Theorem~\ref{thm:values} gives a more precise statement.

\begin{corollary}\label{cor:macro}
Let $M$ be a closed $4$-manifold with $\Riem(M)>1$. Then $\dim_{mc}(M)=0$ if $\pi_1(M)$ is finite, and $\dim_{mc}(M)=1$ if $\pi_1(M)$ is infinite. In particular, $\dim_{mc}(M)=0$ if $\Riem(M)=6$, and $\dim_{mc}(M)=1$ if $\Riem(M)=3$.
\end{corollary}

\begin{proof}
A continuous map from the universal cover $\tilde M$, which is connected, to a polyhedron of dimension $0$ is constant. So $\dim_{mc}(M)=0$ if and only if $\tilde M$ has finite diameter, that is, if and only if $\pi_1(M)$ is finite. It remains to show that $\dim_{mc}(M)\le1$. By Theorem~\ref{thm:values}(3), $\pi_1(M)$ contains a finitely generated free subgroup $F$ of finite index. Let $Y$ be a finite graph with $\pi_1(Y)\cong F$, and let $T$ be its universal cover, a tree. Since $Y$ is aspherical, there is a map $\tilde M/F\to Y$ that induces an isomorphism of fundamental groups, and it lifts to a continuous $F$-equivariant map $\varphi\colon\tilde M\to T$. Choose a compact set $K\subset\tilde M$ whose translates under $F$ cover $\tilde M$. As $F$ acts on $T$ by deck transformations and $\varphi(K)$ is compact, the set $S$ of all $\gamma\in F$ with $\varphi(K)\cap\gamma\varphi(K)\ne\varnothing$ is finite. If $\gamma x$ and $\gamma'x'$, with $x,x'\in K$ and $\gamma,\gamma'\in F$, lie in the same fibre of $\varphi$, then $\varphi(x)=\gamma^{-1}\gamma'\varphi(x')$, so that $\gamma^{-1}\gamma'\in S$. Hence each fibre is contained in a translate of the compact set $\bigcup_{\sigma\in S}\sigma K$. Since $F$ acts on $\tilde M$ by isometries, the fibres have uniformly bounded diameter.
\end{proof}

\section{Maximal metrics for \texorpdfstring{$\Riem\ge2$}{Riem at least 2}}\label{sec:main}

\begin{proof}[Proof of Theorem~\ref{thm:rigidity}]
We first prove the last two statements of the theorem, in Step~1 for $\Riem(g)\ge3$ and in Steps~2 and~3 for $\Riem(g)\ge2$, and then deduce the equivalence in Step~4.

\emph{Step 1: metrics with $\Riem(g)\ge3$.} Let $(M,g)$ be a closed Riemannian $4$-manifold with $\Riem(g)\ge3$ and with infinite fundamental group. Then $\Scal\ge6\lmax>0$ at every point, and $\Ric\ge0$ by Lemma~\ref{lem:C2}. By Theorem~\ref{thm:CG}, the universal Riemannian cover $(\tilde M,\tilde g)$ is isometric to $N\times\R^k$ with $N$ compact, and $k\ge1$ because $\pi_1(M)$ is infinite. Let $n_i\ge2$ be the dimensions of the de Rham factors of $N$, so that $\sum_in_i\le3$. At each point, the curvature operator of $\tilde g$ is the direct sum of the curvature operators of these factors, and it vanishes on the remaining $2$-forms. Hence the estimate \eqref{eq:prodbound} holds: $\Scal\le2\sum_i\binom{n_i}2\,\lmax$. Since $\Scal\ge6\lmax>0$, this is possible only if $N$ is irreducible of dimension three, $k=1$, and equality holds in \eqref{eq:prodbound} at every point. As in \eqref{eq:prodeq}, the curvature operator of $N$ is then a multiple of the identity at each point, so that $N$ has constant positive sectional curvature by Schur's lemma, and $N$ is a round sphere $S^3(r)$. Thus $(M,g)$ is the quotient of $S^3(r)\times\R$ by $\pi_1(M)$, which acts freely and cocompactly as a discrete group of isometries. Moreover $\Riem(g)=3$ by Example~\ref{ex:product}, and $\Riem(M)=3$ by Theorem~\ref{thm:values}(2).

\emph{Step 2: metrics with $\Riem(g)\ge2$, the locally reducible case.} Let $(M,g)$ be a closed Riemannian $4$-manifold with $\Riem(g)\ge2$, and assume that $M$ carries no metric of positive isotropic curvature. Then
\begin{equation}\label{eq:pinch}
\Scal>0\qquad\text{and}\qquad\Scal\ge4\lmax\quad\text{at every point of }M,
\end{equation}
and $g$ has nonnegative isotropic curvature by Proposition~\ref{prop:NIC}. Let $(\tilde M,\tilde g)$ be the universal Riemannian cover of $(M,g)$. It suffices to show that $(\tilde M,\tilde g)$ is isometric to $S^2(r)\times S^2(r)$ or to $(\CP^2,c\,\gFS)$. Indeed, $\tilde M$ is then compact, so that $\pi_1(M)$ is a finite group of isometries of $(\tilde M,\tilde g)$ acting freely; in the second case it is trivial, because every self-map of $\CP^2$ has a fixed point by the Lefschetz fixed point theorem. Moreover $\Riem(M)=2$ by Proposition~\ref{prop:two}.

Assume that $g$ is locally reducible, and let $\tilde M=\R^j\times M_1\times\dots\times M_s$ be the de Rham decomposition, with $\dim M_i=n_i\ge2$ and $j+s\ge2$. As in Step~1, $\Scal\le2\sum_i\binom{n_i}2\,\lmax$, so that $\sum_i\binom{n_i}2\ge2$ by \eqref{eq:pinch}. Two cases remain: $\tilde M=\R\times N$ with $\dim N=3$, and $\tilde M=M_1\times M_2$ with two surfaces.

In the first case, let $r_1\le r_2\le r_3$ be the eigenvalues of the Ricci tensor of $N$ at a point, with orthonormal eigenvectors $e_1,e_2,e_3$, and let $e_4$ be a unit vector tangent to $\R$. In dimension three the curvature operator is $D_h$ with $h=\Ric_N-\frac14\Scal\,\Id$ \cite[Chapter~1]{Be}. Hence, for $\{i,j,k\}=\{1,2,3\}$, the curvature operator $R$ of $\tilde g$ and its Weitzenb\"ock operator $W_2=D_{\Ric}-2R$ satisfy
\begin{align*}
R(e_i\wedge e_j)&=\bigl(\tfrac12\Scal-r_k\bigr)\,e_i\wedge e_j, & R(e_k\wedge e_4)&=0,\\
W_2(e_i\wedge e_j)&=r_k\,e_i\wedge e_j, & W_2(e_k\wedge e_4)&=r_k\,e_k\wedge e_4 .
\end{align*}
As $r_1\le\frac13\Scal$, we get $\lmax=\frac12\Scal-r_1$, and \eqref{eq:pinch} gives $r_1\ge\frac14\Scal>0$. Thus $W_2>0$, and $g$ has positive isotropic curvature by Lemma~\ref{lem:PIC}, contrary to our assumption. In the second case, \eqref{eq:product} and \eqref{eq:pinch} give $K_1(x)+K_2(y)\ge2\max\{K_1(x),K_2(y)\}$ for all $x$ and $y$. Hence $K_1$ and $K_2$ are equal to one positive constant, and $(\tilde M,\tilde g)$ is isometric to $S^2(r)\times S^2(r)$.

\emph{Step 3: the locally irreducible case.} Assume that $g$ is locally irreducible. By Lemma~\ref{lem:Se}, $(\tilde M,\tilde g)$ is a K\"ahler manifold. The remark following Theorem~\ref{thm:Kahler} gives $\Scal\le4\lmax$ on $\tilde M$; with \eqref{eq:pinch}, equality holds at every point, so that $\tilde g$ is K\"ahler--Einstein. Then $g$ is an Einstein metric with nonnegative isotropic curvature, and it is locally symmetric by Theorem~\ref{thm:Einstein}. Thus $(\tilde M,\tilde g)$ is a simply connected K\"ahler symmetric space, irreducible because $g$ is locally irreducible, and of compact type because $\Scal>0$. By the classification \cite[Chapter~X]{He}, the only such space of real dimension four is $\CP^2$ with a multiple of the Fubini--Study metric. Hence $(\tilde M,\tilde g)$ is isometric to $(\CP^2,c\,\gFS)$.

\emph{Step 4: the equivalence.} Let $\Riem(M)\ge2$, so that $\Riem(M)\in\{2,3,6\}$ by Theorem~\ref{thm:values}. If $\Riem(M)=6$, then $M$ is diffeomorphic to $S^4$ or to $\RP^4$, where every metric of constant sectional curvature has positive curvature; so $g$ is $\Riem$-maximal if and only if it has constant sectional curvature, by Theorem~\ref{thm:L}(a). If $\Riem(M)=3$, then $\pi_1(M)$ is infinite, and a $\Riem$-maximal metric is as in (b) by Step~1. If $\Riem(M)=2$, then $M$ carries no metric of positive isotropic curvature, and a $\Riem$-maximal metric is as in (c) by Steps~2 and~3. Conversely, the metrics in (b) and (c) have $\Riem=3$ and $\Riem=2$, respectively, by Example~\ref{ex:product} and \cite[Example~1.1(4)]{L}. Finally, the metrics in (a)--(c) are locally isometric to symmetric spaces.
\end{proof}

The quotients in Theorem~\ref{thm:rigidity}(c) are known. We write $(A,B)$ for the isometry $(x,y)\mapsto(Ax,By)$ of $S^2(r)\times S^2(r)$, where $A,B\in O(3)$; let $\rho\in SO(3)$ be a rotation by the angle $\pi$, and let $\sigma\in O(3)$ be a reflection in a plane.

\begin{proposition}[{\cite[Section~12.2]{Hi}}]\label{prop:quotients}
Every nontrivial finite group $G$ of isometries of $S^2(r)\times S^2(r)$ acting freely is conjugate, in the isometry group, to exactly one of the following seven groups:
\begin{enumerate}
\item[(1)] $\Z_2$, generated by $(-\Id,\Id)$; here $M=\RP^2\times S^2$ and $b_2(M)=1$;
\item[(2)] $\Z_2$, generated by $(-\Id,\rho)$; here $b_2(M)=1$;
\item[(3)] $\Z_2$, generated by $(-\Id,\sigma)$; here $M$ is orientable and $b_2(M)=0$;
\item[(4)] $\Z_2$, generated by $(-\Id,-\Id)$; here $M$ is orientable and $b_2(M)=0$;
\item[(5)] $\Z_2\times\Z_2$, generated by $(-\Id,\Id)$ and $(\Id,-\Id)$; here $M=\RP^2\times\RP^2$ and $b_2(M)=0$;
\item[(6)] $\Z_2\times\Z_2$, generated by $(-\Id,\Id)$ and $(\rho,-\Id)$; here $b_2(M)=0$;
\item[(7)] $\Z_4$, generated by $(x,y)\mapsto(y,-x)$; here $b_2(M)=0$.
\end{enumerate}
Here $M=(S^2\times S^2)/G$, which is non-orientable except in cases \textup{(3)} and \textup{(4)}.
\end{proposition}

The Betti numbers are read off from the action of $G$ on $H^2(S^2\times S^2;\R)$, which is spanned by the pull-backs $\omega_1,\omega_2$ of the area forms of the factors: $(A,B)^*\omega_1=\det A\,\omega_1$ and $(A,B)^*\omega_2=\det B\,\omega_2$, while the generator of (7) maps $\omega_1$ to $\omega_2$ and $\omega_2$ to $-\omega_1$. Hence, up to isometry and scaling, the Riemannian manifolds in Theorem~\ref{thm:rigidity}(c) are $\CP^2$, $S^2\times S^2$ and these seven quotients, with their standard metrics.

\begin{corollary}\label{cor:attained}
Let $M$ be a closed $4$-manifold.
\begin{enumerate}
\item[(a)] If $\Riem(M)=3$, then $M$ carries a $\Riem$-maximal metric if and only if $\pi_1(M)$ is virtually infinite cyclic, and if and only if $M$ is diffeomorphic to a quotient $(S^3\times\R)/\Gamma$ as in Theorem~\ref{thm:CTZ}.
\item[(b)] If $\Riem(M)=2$, then $M$ carries a $\Riem$-maximal metric if and only if $M$ is diffeomorphic to $\CP^2$, to $S^2\times S^2$ or to one of the seven quotients in Proposition~\ref{prop:quotients}. This is not the case if $M=M_1\#M_2$, where neither $M_1$ nor $M_2$ is a homotopy $4$-sphere.
\end{enumerate}
\end{corollary}

\begin{proof}
(a) By Theorems~\ref{thm:values} and~\ref{thm:CTZ}, $M$ is a connected sum of quotients $(S^3\times\R)/\Gamma_i$ and of copies of $\RP^4$. If $M$ carries a $\Riem$-maximal metric, then $M=(S^3\times\R)/\Gamma$ by Theorem~\ref{thm:rigidity}(b), and conversely the standard metric of such a quotient is $\Riem$-maximal. Such a group $\Gamma$ maps with finite kernel onto a discrete cocompact group of isometries of $\R$, so it is virtually infinite cyclic. Conversely, a free product of nontrivial groups is virtually cyclic only if it has a single factor, or two factors of order $2$. So if $\pi_1(M)$ is virtually infinite cyclic, then $M$ is a single quotient $(S^3\times\R)/\Gamma$, or $M=\RP^4\#\RP^4$; the latter is the quotient of $S^3\times\R$ by the group generated by $(x,t)\mapsto(-x,-t)$ and $(x,t)\mapsto(-x,2-t)$.

(b) The first assertion follows from Theorem~\ref{thm:rigidity}(c) and Proposition~\ref{prop:two}(a). Let now $M=M_1\#M_2$ be diffeomorphic to one of these manifolds. Then $\pi_1(M)=\pi_1(M_1)*\pi_1(M_2)$ is finite, of order $d\in\{1,2,4\}$, so that one summand, say $M_2$, is simply connected. The universal cover $\tilde M$ of $M$, which is $\CP^2$ or $S^2\times S^2$, is the connected sum of the universal cover $\tilde M_1$ of $M_1$ and of $d$ copies of $M_2$. Hence $b_2(\tilde M_1)+d\,b_2(M_2)=b_2(\tilde M)\le2$. If the simply connected manifolds $M_2$ and $\tilde M_1$ both have $b_2\ne0$, then $d=1$, $b_2(M_1)=b_2(M_2)=1$ and $M=S^2\times S^2$; but the intersection form of $M_1\#M_2$ is then odd, whereas that of $S^2\times S^2$ is even. If $b_2(\tilde M_1)=0$ and $b_2(M_2)\ne0$ with $d\ge2$, then $d=2$ and $\tilde M=S^2\times S^2$ has the odd intersection form of $M_2\#M_2$, which is again impossible. In the remaining cases, $M_2$, or $M_1$ with $d=1$, is a simply connected closed $4$-manifold with $b_2=0$, that is, a homotopy $4$-sphere.
\end{proof}

\begin{proof}[Proof of Corollary~\ref{cor:main}]
(a) and (b). Let $M$ be $S^2\times S^2$ or $\CP^2$. By Proposition~\ref{prop:two}, $\Riem(M)=2$. By Theorem~\ref{thm:rigidity}(c), a metric $g$ on $M$ has $\Riem(g)=2$ if and only if $(M,g)$ is isometric to $(\CP^2,c\,\gFS)$ or to a quotient of $S^2(r)\times S^2(r)$ by a finite group acting freely, which is trivial since $M$ is simply connected. As $b_2(S^2\times S^2)=2$ and $b_2(\CP^2)=1$, this gives (a) and (b); in (b), an isometry $\varphi\colon(\CP^2,g)\to(\CP^2,c\,\gFS)$ gives $g=c\,\varphi^*\gFS$.

(c) $\Riem(M)=2$ by Proposition~\ref{prop:two}(b), since $\Riem$ does not depend on the orientation. Moreover, $M$ is a connected sum of two manifolds with $b_2\ne0$, so it carries no $\Riem$-maximal metric by Corollary~\ref{cor:attained}(b).
\end{proof}

\begin{example}[Maximal metrics at the value $3$]\label{ex:twisted}
Let $A\in SO(4)$ and $\ell>0$, and let $g_A$ be the metric induced by $S^3(1)\times\R$ on its quotient $M_A$ by the group generated by $(x,t)\mapsto(Ax,t+\ell)$. Since $A$ is isotopic to the identity, $M_A$ is diffeomorphic to $S^3\times S^1$, and $g_A$ is $\Riem$-maximal by Theorem~\ref{thm:rigidity}(b). For $A=\operatorname{diag}(e^{i\theta_1},e^{i\theta_2})$, in the coordinates $x=(\cos\chi\,e^{i\alpha},\sin\chi\,e^{i\beta})$ on $S^3\subset\mathbb C^2$,
\[
g_A=d\chi^2+\cos^2\!\chi\,\bigl(d\alpha+a\,dt\bigr)^2+\sin^2\!\chi\,\bigl(d\beta+b\,dt\bigr)^2+dt^2\quad\text{on }S^3\times(\R/\ell\Z),\qquad a=\tfrac{\theta_1}\ell,\ b=\tfrac{\theta_2}\ell .
\]
By the uniqueness of the de Rham decomposition, $g_A$ is a Riemannian product only if $A=\Id$, and a finite cover of $(M_A,g_A)$ is a Riemannian product only if $A$ has finite order. By Theorem~\ref{thm:rigidity}(b), every $\Riem$-maximal metric on $S^3\times S^1$ is homothetic to some $g_A$; so these metrics form, up to isometry and scaling, a three-parameter family, in which the products $S^3(1)\times S^1(\ell)$ form a one-parameter subfamily. In the same way, the $\Riem$-maximal metrics on $\RP^4\#\RP^4$ are induced by $S^3(r)\times\R$ on its quotients by the groups generated by $(x,t)\mapsto(-x,-t)$ and $(x,t)\mapsto(-x,2c-t)$, with $c>0$.
\end{example}

\begin{remark}\label{rem:sharp}
The topological assumptions in the last two statements of Theorem~\ref{thm:rigidity} cannot be dropped. For the first one, the round sphere $S^4$ has $\Riem=6$ and is not a quotient of $S^3(r)\times\R$. For the second one, let $g_\varepsilon$ be the Berger metric on $S^3$ obtained from the round metric of radius $1$ by multiplying the length of the Hopf fibres by $\varepsilon$, with $\varepsilon^2=\frac45$. Its Ricci tensor has eigenvalues $r_1=\frac85$ and $r_2=r_3=\frac{12}5$, so that $r_1=\frac14\Scal$; by Step~2 above, the product of $(S^3,g_\varepsilon)$ with a circle has $\Riem=2$ and positive isotropic curvature, whereas $\Riem(S^3\times S^1)=3$.
\end{remark}

\begin{remark}[Einstein metrics]\label{rem:einstein}
Let $M$ be a closed $4$-manifold with $\Riem(M)\ge2$. By Theorem~\ref{thm:rigidity}, a $\Riem$-maximal metric on $M$ is Einstein if and only if $\pi_1(M)$ is finite: the metrics in (a) and (c) are Einstein and live on manifolds with finite fundamental group, whereas those in (b) live on manifolds with infinite fundamental group, and their Ricci curvature vanishes in the direction of the factor $\R$. Conversely, an Einstein metric of positive scalar curvature need not be $\Riem$-maximal, and its manifold need not carry any $\Riem$-maximal metric. For $1\le k\le8$, the manifold $\CP^2\#k\,\overline{\CP}^2$ carries an Einstein metric of positive scalar curvature, due to Page \cite{Pa} for $k=1$, to Chen, LeBrun and Weber \cite{CLW} for $k=2$, and to Tian \cite{Ti} for $3\le k\le8$. By Corollary~\ref{cor:main}(c), it has $\Riem=2$ and carries no $\Riem$-maximal metric.
\end{remark}

\section{Maximal metrics for \texorpdfstring{$\Riem=1$}{Riem equal to 1}}\label{sec:one}

The model at the value $1$ is the Riemannian product $(S^2,h)\times\R^2$, where $h$ is a metric of positive Gauss curvature $K_h$ on $S^2$: by Example~\ref{ex:product}, it satisfies $\Scal=2K_h$ and $\lmax=K_h$, so that $\Scal/(2\lmax)=1$ at every point.

\begin{proof}[Proof of Theorem~\ref{thm:levelone}]
(1) Let $\Gamma$ be the group in question, so that $M=(S^2\times\R^2)/\Gamma$ and $\pi_1(M)\cong\Gamma$; then $\Riem(g)=1$ by Example~\ref{ex:product}. By the uniqueness of the de Rham decomposition, each element of $\Gamma$ is a product of an isometry of $(S^2,h)$ and an isometry of $\R^2$. The isometry group of $(S^2,h)$ is compact. Hence, exactly as in the proof of Proposition~\ref{prop:one}(b), the image $\bar\Gamma$ of $\Gamma$ in the isometry group of $\R^2$ is discrete and cocompact, the kernel of $\Gamma\to\bar\Gamma$ is finite, and $\Gamma$ is not virtually free. Thus $\Riem(M)\le1$ by Theorem~\ref{thm:values}(3), so that $\Riem(M)=1$ and $g$ is $\Riem$-maximal. By Bieberbach's theorem, the translations in $\bar\Gamma$ form a subgroup of finite index; let $\Gamma_0\subset\Gamma$ be its preimage. A nonzero constant vector field on $\R^2$ is invariant under $\Gamma_0$, so it induces a nowhere vanishing vector field on $(S^2\times\R^2)/\Gamma_0$, which is a finite cover of $M$. Hence $\chi(M)=0$.

(2) Let $g$ be a $\Riem$-maximal metric on $M$, so that $\Riem(g)=1$. Then $g$ has positive scalar curvature, and nonnegative bi-Ricci curvature by Lemma~\ref{lem:C2}. Let $M'$ be a finite cover of $M$ that is orientable and admits a map of nonzero degree to $X\times T^2$. By Theorem~\ref{thm:CKL}, applied to the lift of $g$ to $M'$, the universal Riemannian cover of $(M,g)$ is isometric to a product $\tilde X\times\R^2$, where $\tilde X$ is the universal cover of a compact surface $X'$ and $\R^2$ is flat. The scalar curvature of this product is twice the Gauss curvature of $\tilde X$, which is therefore positive. By the Gauss--Bonnet theorem, $X'$ is a sphere or a projective plane, so that $\tilde X$ is a sphere $(S^2,h)$ with $K_h>0$. Hence $(M,g)$ is the quotient of $(S^2,h)\times\R^2$ by $\pi_1(M)$, which acts freely and cocompactly as a discrete group of isometries.
\end{proof}

\begin{corollary}\label{cor:S2T2}
\textup{(a)} A Riemannian metric $g$ on $S^2\times T^2$ is $\Riem$-maximal if and only if $(S^2\times T^2,g)$ is isometric to a quotient of a product $(S^2,h)\times\R^2$ as in Theorem~\ref{thm:levelone}\textup{(1)}.

\textup{(b)} Let $M$ be a closed $4$-manifold with $\Riem(M)=1$ and $\chi(M)\ne0$ that satisfies the hypothesis of Theorem~\ref{thm:levelone}\textup{(2)}. Then $M$ carries no $\Riem$-maximal metric. This applies to $S^2\times\Sigma_\gamma$ with $\gamma\ge2$ and to $(S^2\times T^2)\#\CP^2$.
\end{corollary}

\begin{proof}
(a) By Proposition~\ref{prop:one}, $\Riem(S^2\times T^2)=1$, and the hypothesis of Theorem~\ref{thm:levelone}(2) holds with the identity map. So (a) follows from the two parts of Theorem~\ref{thm:levelone}.

(b) By Theorem~\ref{thm:levelone}(2), a $\Riem$-maximal metric on $M$ would be as in Theorem~\ref{thm:levelone}(1), which gives $\chi(M)=0$. The manifolds $S^2\times\Sigma_\gamma$ and $(S^2\times T^2)\#\CP^2$ have $\Riem=1$ by Proposition~\ref{prop:one}. They are orientable and admit maps of degree one to $S^2\times T^2$: the product of the identity of $S^2$ with a map $\Sigma_\gamma\to T^2$ of degree one, and the map that collapses the summand $\CP^2$ to a point. Their Euler characteristics are $4(1-\gamma)$ and $1$.
\end{proof}

\begin{example}\label{ex:S2T2}
Let $h$ be a metric of positive Gauss curvature on $S^2$, and let $\Lambda\subset\R^2$ be a lattice. The Riemannian product of $(S^2,h)$ with the flat torus $\R^2/\Lambda$ is a $\Riem$-maximal metric on $S^2\times T^2$. If $h=dr^2+f(r)^2d\vartheta^2$ is rotationally symmetric, there are also twisted examples. For $a,b\in\R$, let $\Gamma$ be the group of the isometries
\[
(r,\vartheta,x,y)\longmapsto(r,\ \vartheta+a\lambda_1+b\lambda_2,\ x+\lambda_1,\ y+\lambda_2),\qquad(\lambda_1,\lambda_2)\in\Lambda,
\]
of $(S^2,h)\times\R^2$. The function $\theta=\vartheta-ax-by$ is invariant under $\Gamma$, so that the quotient is $S^2\times(\R^2/\Lambda)$ with the metric
\[
g_{a,b}=dr^2+f(r)^2\bigl(d\theta+a\,dx+b\,dy\bigr)^2+dx^2+dy^2 ,
\]
which is $\Riem$-maximal by Theorem~\ref{thm:levelone}(1). Since $h$ is arbitrary, the $\Riem$-maximal metrics on $S^2\times T^2$ form an infinite-dimensional family, and they are locally homogeneous only if $K_h$ is constant.
\end{example}

Thus, in contrast with the values $2$, $3$ and $6$, where the $\Riem$-maximal metrics on a given manifold form a finite-dimensional family, at the value $1$ they can form an infinite-dimensional one. Whether all $\Riem$-maximal metrics at the value $1$ are quotients of products $(S^2,h)\times\R^2$ is discussed in Section~\ref{sec:questions}.

\section{Remarks and open questions}\label{sec:questions}

\subsection{Maximal metrics}\label{sec:qmax}
The $\Riem$-maximal metrics are distinguished metrics of positive scalar curvature, and the manifolds that carry them form a natural class. All the $\Riem$-maximal metrics in Theorems~\ref{thm:rigidity} and~\ref{thm:levelone} are locally isometric to $S^4(r)$, $(\CP^2,c\,\gFS)$, $S^2(r)\times S^2(r)$, $S^3(r)\times\R$ or $(S^2,h)\times\R^2$ with $K_h>0$; in particular, they have nonnegative curvature operator. Conversely, by a theorem of Hamilton \cite[Theorem~1.3]{Ha86}, a closed $4$-manifold that carries a metric of nonnegative curvature operator and of positive scalar curvature is diffeomorphic to a quotient of $S^4$, $\CP^2$, $S^2\times S^2$, $S^3\times\R$ or $S^2\times\R^2$ by a group of isometries of the standard metric acting freely; the flat manifolds, which also occur in Hamilton's theorem, carry no metric of positive scalar curvature \cite{GL83}. The standard metric of each of these quotients is $\Riem$-maximal, by Theorem~\ref{thm:values} and Propositions~\ref{prop:two} and~\ref{prop:one}, and by Theorem~\ref{thm:rigidity} no other manifold with $\Riem(M)\ge2$ carries a $\Riem$-maximal metric. A complete classification of the $\Riem$-maximal metrics, and of the manifolds that carry them, remains open.

\begin{enumerate}
\item[(Q1)] Let $M$ be a closed $4$-manifold with $\Riem(M)>0$. Does every $\Riem$-maximal metric on $M$ have nonnegative curvature operator?
\end{enumerate}

A positive answer would show that the manifolds with $\Riem(M)>0$ that carry $\Riem$-maximal metrics are exactly the quotients above. By Theorems~\ref{thm:rigidity} and~\ref{thm:levelone}, the answer is positive if $\Riem(M)\ge2$, and if $\Riem(M)=1$ and $M$ satisfies the hypothesis of Theorem~\ref{thm:levelone}(2). This hypothesis does not always hold. By Proposition~\ref{prop:one}, there is a closed orientable $4$-manifold $M$ with $\Riem(M)=1$ and $\pi_1(M)\cong SL_3(\Z)$. Every subgroup of finite index of $SL_3(\Z)$ has finite abelianization, by Kazhdan's property (T); so every finite cover of $M$ has vanishing first Betti number, and it admits no map of nonzero degree to a product $X\times T^2$, since such a map is injective in real cohomology. We do not know whether $M$ carries a $\Riem$-maximal metric.

\subsection{The intervals \texorpdfstring{$(0,1)$}{(0,1)} and \texorpdfstring{$(1,2)$}{(1,2)}}\label{sec:qvalues}
All the values of $\Riem(M)$ determined in this paper belong to $\{0,1,2,3,6\}$, whereas Theorem~\ref{thm:values} leaves the intervals $(0,1)$ and $(1,2)$ open (Figure~\ref{fig:ladder4}).

\begin{enumerate}
\item[(Q2)] Is there a closed $4$-manifold $M$ with $\Riem(M)\in(0,1)$, or with $\Riem(M)\in(1,2)$?
\end{enumerate}

A manifold with $\Riem(M)\in(1,2)$ has virtually free fundamental group, by Theorem~\ref{thm:values}(3). Test cases are the spun lens spaces $M_n=\partial\bigl((L\setminus B)\times D^2\bigr)$, where $L$ is a lens space with fundamental group $\Z_n$, $n\ge2$, and $B\subset L$ is an open ball. The manifold $M_n$ is obtained from $L\times S^1$, which has $\Riem=3$, by a surgery on a circle $\{p\}\times S^1$; hence $\Riem(M_n)\ge1$ by Theorem~\ref{thm:L}(b). Moreover, $\pi_1(M_n)\cong\Z_n$ and $\chi(M_n)=2$, so that the universal cover of $M_n$ has second Betti number $2n-2>0$; thus $\pi_2(M_n)\ne0$, and $\Riem(M_n)\le2$ by Theorem~\ref{thm:values}(3). For $n=2$, the manifold $\RP^3\setminus B$ is the disc bundle of the tautological line bundle $\gamma$ over $\RP^2$, so that $M_2$ is the sphere bundle of $\gamma\oplus\varepsilon^2$, where $\varepsilon^2$ is the trivial plane bundle; this is the quotient~\textup{(3)} of Proposition~\ref{prop:quotients}, and $\Riem(M_2)=2$. We do not know $\Riem(M_n)$ for $n\ge3$.

As for the interval $(0,1)$, recall that $\Riem(M)\le1$ if $\pi_1(M)$ is not virtually free, with equality for the manifolds obtained by surgeries of codimension at least $3$ from manifolds with $\Riem\ge1$ (Proposition~\ref{prop:one}). We do not know whether equality holds for every closed $4$-manifold that admits a metric of positive scalar curvature and whose fundamental group is not virtually free. By a theorem of Bamler, Li and Mantoulidis \cite[Theorem~1.4]{BLM}, every closed oriented $4$-manifold that admits a metric of positive scalar curvature is obtained from a closed oriented orbifold, possibly disconnected, with isolated singularities and vanishing first Betti number, which also admits such a metric, by connected sums, possibly at orbifold points, and by surgeries on circles. In view of Theorem~\ref{thm:L}(b), this suggests looking for values in $(0,1)$ among manifolds, or orbifolds, with vanishing first Betti number.

\subsection{Exotic smooth structures}\label{sec:qexotic}
The invariant $\Riem$ depends on the smooth structure, and not only on the homeomorphism type. Consider first a simply connected closed $4$-manifold $M$. By Theorems~\ref{thm:values} and~\ref{thm:CTZ}, $\Riem(M)>2$ only if $M$ is diffeomorphic to $S^4$; in particular, $\Riem(\Sigma)\le2$ for every homotopy $4$-sphere $\Sigma$ that is not diffeomorphic to $S^4$. By Theorem~\ref{thm:rigidity}, if $\Riem(M)\ge2$ and $M$ carries a $\Riem$-maximal metric, then $M$ is diffeomorphic to $S^4$, $\CP^2$ or $S^2\times S^2$. The connected sums $N=k\,\CP^2\#\,l\,\overline{\CP}^2\#\,m\,(S^2\times S^2)$ with $k+l+m\ge1$ have $\Riem(N)=2$ (Proposition~\ref{prop:two}), and every simply connected closed $4$-manifold that admits a metric of positive scalar curvature is homeomorphic to $S^4$ or to some $N$, by the theorems of Lichnerowicz, Donaldson and Freedman \cite{Fr,GS}. However, a manifold homeomorphic to some $N$ may have $\Riem=0$. For instance, a smooth quintic surface $X\subset\CP^3$ is homeomorphic to $9\,\CP^2\#44\,\overline{\CP}^2$ \cite{Fr,GS}, and $\Riem(X)=0$ by Corollary~\ref{cor:symplectic}, since $X$ is a K\"ahler surface with $b^+=9$, hence neither rational nor ruled.

\begin{enumerate}
\item[(Q3)] Is $\Riem(M)\in\{0,2,6\}$ for every simply connected closed $4$-manifold $M$? If $\Riem(M)=2$, is $M$ diffeomorphic to a connected sum of copies of $\CP^2$, $\overline{\CP}^2$ and $S^2\times S^2$?
\end{enumerate}

Both questions have a positive answer if every simply connected closed $4$-manifold that admits a metric of positive scalar curvature is diffeomorphic to $S^4$ or to some $N$, which is not known. Theorem~\ref{thm:L}(b) gives some information on homotopy spheres: if a homotopy $4$-sphere $\Sigma$ bounds a compact $5$-manifold that has a handle decomposition with handles of index at most $2$, then $\Sigma$ is obtained from $S^4$ by surgeries of codimension at least $3$, and therefore $\Riem(\Sigma)\ge1$.

Without simple connectivity, an exotic smooth structure can have positive $\Riem$. Let $X$ be the circle sum of seven copies of $\RP^4$ \cite{HKT}. A circle sum $M_1\#_{S^1}M_2$ is the result of a surgery on $M_1\#M_2$ along the connected sum of the two circles; so $X$ is obtained from $\#_7\RP^4$, which has $\Riem=3$, by six surgeries of codimension $3$, and $\Riem(X)\ge1$ by Theorem~\ref{thm:L}(b). On the other hand, $X$ is homeomorphic \cite[Theorem~1]{HKT} but not diffeomorphic \cite{St} to $N'=\RP^4\#3\,(S^2\times S^2)$, which has $\Riem=2$ by Proposition~\ref{prop:two}: the two manifolds have the same Euler characteristic, $w_2$-type and Stiefel--Whitney number $w_1^4$, and their $\eta$-invariants, $\pm\frac78$ and $\pm\frac18$, agree up to sign modulo $\Z$ but not modulo $2\Z$. Thus $1\le\Riem(X)\le2$, the upper bound because $\pi_2(X)\ne0$, and we do not know whether $\Riem(X)<2$.

\end{document}